\documentclass[11pt]{amsart}
\usepackage{hyperref}
\usepackage{amssymb}
\usepackage[a4paper,hmargin=1in,top=1in,bottom=1in]{geometry}
\usepackage{tikz}
\usetikzlibrary{arrows.meta,calc}
\hypersetup{hidelinks}

\newtheorem{theorem}{Theorem}[section]
\newtheorem{corollary}{Corollary}[section]

\newtheorem{lemma}[theorem]{Lemma}
\newtheorem*{corollary*}{Corollary}
\numberwithin{equation}{section}

\newcommand{\T}{\mathbb T}
\newcommand{\D}{\mathbb D}
\newcommand{\Z}{\mathbb Z}
\newcommand{\ind}{\mathbf 1}
\newcommand{\anc}{\operatorname{Anc}}
\newcommand{\dep}{\operatorname{dep}}
\newcommand{\cV}{\mathcal V}
\newcommand{\cL}{\mathcal L}
\newcommand{\cH}{\mathcal H}
\newcommand{\cU}{\mathcal U}
\newcommand{\cR}{\mathcal R}
\newcommand{\cC}{\mathcal C}
\newcommand{\subhead}[1]{\par\smallskip\noindent\textsc{#1.}\enspace}

\newcommand{\parhead}[1]{\par\medskip\noindent\textsc{#1.}\enspace}

\title{Carleson embeddings, weak factorisation and Hankel forms in the bidisc}

\author{Adem Limani}
\address{Centre for Mathematical Sciences, Lund University, Sweden}
\email{adem.limani@math.lu.se}
\thanks{The first author was supported by Vetenskapsr\aa det, Starting grant 2025-05093.}

\author{Karl-Mikael Perfekt}
\address{Department of Mathematical Sciences, Norwegian University of Science and Technology (NTNU), Trondheim, Norway}
\email{karl-mikael.perfekt@ntnu.no}
\thanks{The second author was supported by grant no. 334466 of the Research Council of Norway.}

\author{Eskil Rydhe}
\address{Centre for Mathematical Sciences, Lund University, Sweden}
\email{eskil.rydhe@math.lu.se}
\thanks{The third author was supported by Vetenskapsrådet, grant 2022-04307.}

\dedicatory{A preliminary announcement\\ 15 December 2026}
\date{}

\begin{document}

\begin{abstract}
A finite positive Borel measure on the bidisc $\D^2$ which is a Carleson measure for the Hardy space $H^2$, but not for $H^1$, is constructed. The construction has several profound consequences. First, the analogue of Nehari's theorem fails on the bidisc, that is, there are bounded Hankel forms on $H^2$ which do not extend to bounded linear functionals on $H^1$. Equivalently, the weak product $H^2\odot H^2$ is a proper subspace of $H^1$, so that not every function in $H^1$ admits a weak factorization. Moreover, the analytic Carleson embedding does not imply the harmonic one, and counterexamples already occur within Carleson's quilt construction. 
\end{abstract}

\maketitle


\section{Introduction}

\subsection{The classical setting in one complex variable}

In the classical theory of Hardy spaces on the unit disc $\D$, the fact that
every $F\in H^1(\D)$ can be written as $F=gh$ with $g,h\in H^2(\D)$ and
$\|g\|_2\|h\|_2=\|F\|_1$ is
heavily exploited, in various ways. In particular, the following classical
results stem from it.
\begin{enumerate}
\item[(i)] \textbf{Carleson measures.} Every Carleson measure for $H^2(\D)$ is a
Carleson measure for $H^1(\D)$.
\item[(ii)] \textbf{Nehari's theorem.} Every bounded Hankel form on $H^2(\D)$
extends to a bounded linear functional on $H^1(\D)$.
\item[(iii)] \textbf{Hankel forms and BMO.} A Hankel form on $H^2(\D)$ is bounded
exactly when its symbol lies in BMO, with comparable norms.
\end{enumerate}
Indeed, (i) and (ii) follow from the factorization, and (iii) combines (ii)
with Fefferman's duality between $H^1$ and BMO \cite{FS}. Independently of the
factorization, a Carleson measure for $H^2(\D)$ is also a Carleson measure for
the harmonic Hardy space $h^2(\D)$, by the trivial decomposition $u=f+\bar g$
with $f,g\in H^2(\D)$. The precise
definitions are given in Section~\ref{sec:main}.

The main purpose of this note is to show that a single construction
demonstrates that all three relations fail in the setting of the bidisc
$\D^2$.

\subsection{Main results}\label{sec:main}

For $1\le p<\infty$ let $h^p=h^p(\D^2)$ be the space of separately harmonic
functions $u$ on $\D^2$ with
\[
 \|u\|_p^p=\sup_{0<r<1}\int_{\T^2}|u(rz,rw)|^p\,dm(z,w)<\infty,
\]
where $\T^2$ is the distinguished boundary of $\D^2$ and $m$ is normalized
Haar measure on $\T^2$, or on $\T$ (which one will be clear from the
context). Occasionally, it will also be convenient to use the notation
$|E|=m(E)$. The Hardy space $H^p=H^p(\D^2)$ is the subspace of holomorphic
functions in $h^p$, and we identify functions in $H^2$ with their boundary
values. Recall that a positive finite Borel measure $\nu$ on $\D^2$ is a
Carleson measure for $H^p$, respectively $h^p$, if
\begin{equation}\label{embedding}
 \int_{\D^2}|f|^p\,d\nu\le C\|f\|_p^p
\end{equation}
for all $f\in H^p$, respectively $f\in h^p$. Our main result is the following theorem.

\begin{theorem}\label{main}
There is a positive finite Borel measure $\nu$ on $\D^2$ such that
\[
 \int_{\D^2}|f|^2\,d\nu\lesssim\|f\|_2^2\qquad(f\in H^2),
\]
while there are $G\in H^1$ and $u\in h^2$ with
\[
 \int_{\D^2}|G|\,d\nu=\int_{\D^2}|u|^2\,d\nu=\infty .
\]
\end{theorem}

In other words, $\nu$ is a Carleson measure for $H^2$, but neither for $H^1$
nor for the larger harmonic space $h^2$. In fact, we shall see that the
function $G$ even belongs to $\bigcap_{1\le p<2}H^p$ (see
Section~\ref{sec:cor}), but the failure for $H^1$ is the principal point. Theorem~\ref{main} answers two questions raised by
Chalmoukis and Dayan in \cite{CD}.

Below, we present three important consequences of Theorem~\ref{main},
related to Hankel forms, product BMO, and weak factorization of $H^1$, in
that order.

\parhead{Hankel forms}
Let $P_+$ be the orthogonal projection of $L^2(\T^2)$ onto $H^2$. For
$b\in H^2$ the Hankel form with symbol $b$ is defined as
\[
 \Gamma_b(f,g)=\int_{\T^2}fg\,\bar b\,dm
\]
for analytic polynomials $f,g$. It is said to be bounded if
\[
 |\Gamma_b(f,g)|\le C\|f\|_{H^2}\|g\|_{H^2}
\]
for all analytic polynomials $f,g$. If $b=P_+\varphi$ with
$\varphi\in L^\infty(\T^2)$, then one easily verifies that
$\Gamma_b(f,g)=\int fg\,\bar\varphi\,dm$, and so
$\|\Gamma_b\|_{H^2\to H^2}\le\|\varphi\|_\infty$. In the setting of the unit
disc $\D$, the converse statement is the celebrated theorem of Nehari. 

In their influential work on commutators and product BMO, Ferguson
and Lacey \cite{FL} asserted that Nehari's theorem extends to the
bidisc. Almost two decades later a gap was identified in their proof. A counterexample to a key estimate in the proof appears in \cite[Section~10]{HTV}. The first consequence of Theorem~\ref{main} is that the proposed
extension of Nehari's theorem is itself false.

\begin{corollary} \label{cor:neharifail}
There is $b\in H^2(\D^2)$ such that $\Gamma_b$ is bounded, but
$b\neq P_+\varphi$ for every $\varphi\in L^\infty(\T^2)$.
\end{corollary}

\parhead{Product BMO}
Let $b\in L^2(\T^2)$ and let $P[b]$ denote its product Poisson
extension to $\D^2$. Following Chang and Fefferman, $b$ belongs
to the product space $\mathrm{BMO}(\T^2)$ if its averages in
each variable belong to $\mathrm{BMO}(\T)$ and the measure
\[
 d\sigma_b(z,w)=|\nabla_z\nabla_wP[b](z,w)|^2
 (1-|z|^2)(1-|w|^2)\,dA(z)\,dA(w)
\]
satisfies the open set Carleson condition \eqref{open} below. Requiring this only
for rectangles $U=I\times J$ gives the larger space of rectangular BMO, and
Carleson's construction below shows that the two spaces differ
\cite{C,ChF85}. By the duality theorem of Chang and Fefferman,
$\mathrm{BMO}(\T^2)$ is the dual space of the real product Hardy space
\cite{ChF85, CF}. Again, on the unit disc $\D$, Fefferman's duality
theorem turns Nehari's theorem into the statement that $\Gamma_b$ is bounded
if and only if the symbol $b$ belongs to BMO. A rephrasing of Corollary~\ref{cor:neharifail} is as follows.

\begin{corollary} \label{cor:BMOfail}
There is $b\in H^2(\D^2)$ such that $\Gamma_b$ is bounded, but
$b\notin\mathrm{BMO}(\T^2)$.
\end{corollary}

\parhead{Weak factorization}
Again, in the setting of the unit disc, any $F\in H^1$ with $\|F\|_1=1$ can
be expressed as a product $F=gh$ with $\|g\|_2\|h\|_2=1$. It was observed long
ago \cite{Rosay, Rudinpolydiscbook} that a direct analogue of this
factorization fails drastically in $H^1(\D^2)$. The claimed Nehari theorem proposed an alternative, as it is equivalent to the statement that
every $F\in H^1(\D^2)$ admits a decomposition
\begin{equation}\label{weakfact}
 F=\sum_k g_kh_k,\qquad g_k,h_k\in H^2(\D^2),\qquad
 \sum_k\|g_k\|_2\|h_k\|_2\le c\,\|F\|_1,
\end{equation}
for some absolute constant $c>0$. 

\begin{corollary} \label{cor:weakfactfails}
There is $F\in H^1(\D^2)$ which is not of the form $F=\sum g_kh_k$ with
$g_k,h_k\in H^2(\D^2)$ and $\sum\|g_k\|_2\|h_k\|_2<\infty$.
\end{corollary}

\parhead{The two geometric conditions}
Given an arc $I\subset\T$ with center $\xi_I$, we denote by
\[
 S(I)=\{t\zeta:\zeta\in I,\ 1-|I|\le t<1\}
\]
its Carleson square, and we put $z_I=\sqrt{1-|I|}\,\xi_I$, so that
$z_I\in S(I)$ and $1-|z_I|^2=|I|$. For arcs $I,J$ and an open set
$U\subset\T^2$ let
\[
 S(I\times J):=S(I)\times S(J),\qquad z_{I\times J}=(z_I,z_J),\qquad
 S(U)=\bigcup_{I\times J\subset U}S(I\times J).
\]
The celebrated theorem of Chang \cite{Ch} characterizes the embedding measures of
$h^p$, $1<p<\infty$, by the open set condition
\begin{equation}\label{open}
 \nu(S(U))\le C|U|\qquad(U\subset\T^2\text{ open}),
\end{equation}
often called the Chang--Fefferman condition, see \cite{ChF85} and
\cite[Section~3]{CD}. It replaces the Carleson square condition of one
variable. By Chang's theorem, the measure of Theorem~\ref{main} violates the
open set condition, since it is not a Carleson measure for $h^2$. The
analytic Carleson embedding for $p=2$ lies between two geometric conditions,
\[
 \begin{array}{ccccc}
 \displaystyle\sup_U\frac{\nu(S(U))}{|U|}<\infty
 &\Longrightarrow& H^2\hookrightarrow L^2(\nu)
 &\Longrightarrow& \displaystyle\sup_{I,J}\frac{\nu(S(I\times J))}{|I|\,|J|}<\infty\\[2ex]
 \text{\small (open set condition)} && \text{\small (analytic Carleson embedding)} && \text{\small (rectangle condition)}
 \end{array}
\]
The first implication follows from $H^2\subset h^2$. The second
implication follows by
testing on products of reproducing kernels,
\[
 k(z,w)=\frac{1}{(1-\overline{z_I}\,z)(1-\overline{z_J}\,w)} .
\]
Indeed $\|k\|_2^2=(|I|\,|J|)^{-1}$, while $|k|^2\gtrsim(|I|\,|J|)^{-2}$ on
$S(I\times J)$.
Neither implication can be reversed. For the first, this is
Theorem~\ref{main}. For the second, Carleson's construction below gives measures
which satisfy the rectangle condition but are not Carleson measures for
$h^2$. As observed by Chalmoukis and Dayan \cite{CD}, symmetrizing them
gives measures which are not Carleson measures for $H^2$ either, see
Section~\ref{sec:cor}. The open set condition also gives the embedding for $H^1$. Indeed, for $f\in H^1$ the function
$|f|^{1/2}$ is dominated by the product Poisson extension of its boundary
values, and these lie in $L^2(\T^2)$ with norm $\|f\|_1^{1/2}$.

\parhead{Carleson's construction}
In a Mittag-Leffler report \cite{C}, Carleson showed that the rectangle
condition does not imply the open set condition. The heart of his
counterexample is a construction of sets. For every $\varepsilon>0$ there is
a finite family $\cR$ of dyadic rectangles in $\T^2$ with
\begin{equation}\label{carlesonsets}
 \sum_{R\in\cR}|R|=1,\qquad
 \sum_{\substack{R\in\cR\\R\subseteq Q}}|R|\le|Q|\quad(Q\ \text{dyadic}),\qquad
 \Big|\bigcup_{R\in\cR}R\Big|<\varepsilon,
\end{equation}
see also \cite[Section~5]{CD}. The measure $\sum_{R\in\cR}|R|\,\delta_{z_R}$
then satisfies the rectangle condition uniformly, but the best constant in the open set condition is at least $1/\varepsilon$. Note that
$(1-|z_I|^2)(1-|z_J|^2)=|I\times J|$, so these are the measures of Carleson
sequences. Here and below $z_R=z_{I\times J}$ for $R=I\times J$. Surprisingly, the next result shows that measures of exactly this
form can still be Carleson measures for $H^2$, while the open set condition
fails for them.

\begin{theorem}\label{quilt}
For every integer $n\ge1$ there exists a finite family $\cR_n$ of dyadic
rectangles in $\T^2$, all of equal area, such that
\[
 \sum_{R\in\cR_n}|R|=1,\qquad
 \sum_{\substack{R\in\cR_n\\R\subseteq Q}} |R|\le |Q|\quad(Q\ \text{dyadic}),\qquad
 \Big|\bigcup_{R\in\cR_n}R\Big|\lesssim \frac1n,
\]
and yet $\nu_n=\sum_{R\in\cR_n}|R|\,\delta_{z_R}$ is a Carleson measure for
$H^2$, with a constant independent of $n$.
\end{theorem}


The rectangles in Theorem~\ref{quilt} will be constructed explicitly.
We make no claim concerning Carleson's original family.
We also have the following corollary.

\begin{corollary}
\label{H1open}
There is a finite positive atomic measure $\nu$ on $\D^2$ which is Carleson for $H^1$ but fails the open set Carleson condition \eqref{open}.
\end{corollary}

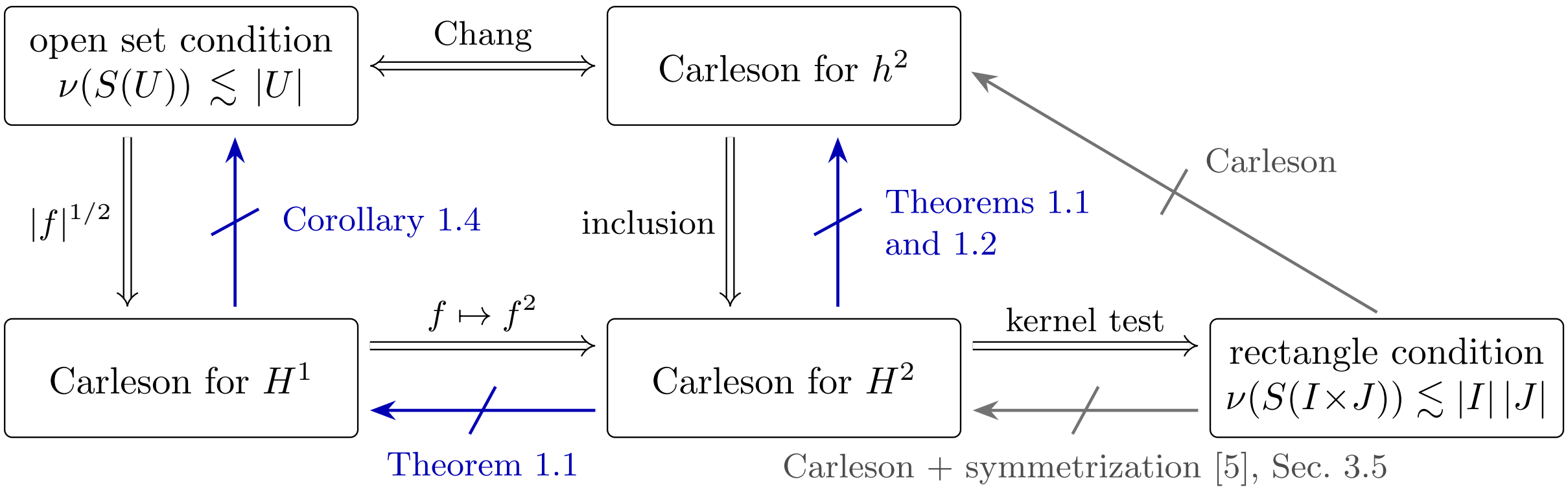
\begin{figure}[t]
\centering
\resizebox{\linewidth}{!}{%
\begin{tikzpicture}[
 box/.style={draw,rounded corners=2pt,align=center,inner sep=4pt,font=\small,minimum height=1.1cm,text width=3.0cm},
 imp/.style={-{Implies},double,double distance=1.6pt,shorten >=3pt,shorten <=3pt},
 eqv/.style={{Implies}-{Implies},double,double distance=1.6pt,shorten >=3pt,shorten <=3pt},
 non/.style={-{Stealth[length=2.4mm]},thick,blue!70!black,shorten >=3pt,shorten <=3pt},
 nonk/.style={-{Stealth[length=2.4mm]},thick,black!55,shorten >=3pt,shorten <=3pt}]

\node[box] (os) at (0,2.9) {open set condition\\ $\nu(S(U))\lesssim|U|$};
\node[box] (h2h) at (5.6,2.9) {Carleson for $h^2$};
\node[box] (H1) at (0,0) {Carleson for $H^1$};
\node[box] (H2) at (5.6,0) {Carleson for $H^2$};
\node[box] (rect) at (11.2,0) {rectangle condition\\ $\nu(S(I\times J))\lesssim|I|\,|J|$};

\draw[eqv] (os) -- node[above,font=\footnotesize]{Chang} (h2h);

\draw[imp] ([xshift=-5mm]os.south) --
 node[left,font=\footnotesize]{$|f|^{1/2}$}
 ([xshift=-5mm]H1.north);
\draw[non] ([xshift=5mm]H1.north) --
 coordinate[midway](d) ([xshift=5mm]os.south);
\draw[blue!70!black,thick]
 ($(d)+(-2.2mm,-1.2mm)$) -- ($(d)+(2.2mm,1.2mm)$);
\node[right,font=\footnotesize,text=blue!70!black]
 at ($(d)+(3mm,0)$) {Corollary~\ref{H1open}};

\draw[imp] ([xshift=-5mm]h2h.south) --
 node[left,font=\footnotesize]{inclusion}
 ([xshift=-5mm]H2.north);
\draw[non] ([xshift=5mm]H2.north) --
 coordinate[midway](a) ([xshift=5mm]h2h.south);
\draw[blue!70!black,thick]
 ($(a)+(-2.2mm,-1.2mm)$) -- ($(a)+(2.2mm,1.2mm)$);
\node[right,font=\footnotesize,text=blue!70!black,align=left]
 at ($(a)+(3mm,0)$) {Theorems~\ref{main}\\ and~\ref{quilt}};

\draw[imp] ([yshift=3mm]H1.east) --
 node[above,font=\footnotesize]{$f\mapsto f^2$}
 ([yshift=3mm]H2.west);
\draw[non] ([yshift=-3mm]H2.west) --
 coordinate[midway](b) ([yshift=-3mm]H1.east);
\draw[blue!70!black,thick]
 ($(b)+(-1.2mm,-2.2mm)$) -- ($(b)+(1.2mm,2.2mm)$);
\node[below,font=\footnotesize,text=blue!70!black]
 at ($(b)+(0,-2.5mm)$) {Theorem~\ref{main}};

\draw[imp] ([yshift=3mm]H2.east) --
 node[above,font=\footnotesize]{kernel test}
 ([yshift=3mm]rect.west);
\draw[nonk] ([yshift=-3mm]rect.west) --
 coordinate[midway](c) ([yshift=-3mm]H2.east);
\draw[black!55,thick]
 ($(c)+(-1.2mm,-2.2mm)$) -- ($(c)+(1.2mm,2.2mm)$);
\node[below,font=\footnotesize,text=black!70]
 at ($(c)+(0,-2.5mm)$) {Carleson + symmetrization \cite{CD}, Sec.~\ref{sec:cor}};

\draw[nonk] (rect.north) --
coordinate[midway](e) (h2h.east);
\draw[black!55,thick]
($(e)+(-1.2mm,-2.1mm)$) -- ($(e)+(1.2mm,2.1mm)$);
\node[above right,font=\footnotesize,text=black!70]
at ($(e)+(1.5mm,0.5mm)$) {Carleson};

\end{tikzpicture}}
\caption{Relations between Carleson conditions for a positive finite Borel
measure on $\D^2$. Crossed arrows are non-implications, and those in blue
are established in this paper.}
\label{fig:implications}
\end{figure}

Figure~\ref{fig:implications} summarizes the relations between the
conditions discussed above.

\parhead{Higher dimensions}
We remark that all results hold in the setting of the polydisc $\D^d$ for
every integer $d\ge2$, and we treat $d=2$ only for simplicity. Indeed,
restriction to $\D^2\times\{0\}$ maps $H^p(\D^d)$ contractively into
$H^p(\D^2)$, by the sub-mean value property in the remaining variables. So
the measures may be placed on $\D^2\times\{0\}$ and the functions taken to
depend on the first two variables only.

In particular, Nehari's theorem and weak factorization fail on $\D^d$ for
every $d\ge2$, contrary also to the extension to $d>2$ by Lacey and
Terwilleger \cite{LT}. On the infinite polydisc, which corresponds to
Dirichlet series, the failure of Nehari's theorem was already shown by Ortega-Cerd\`a and Seip \cite{OCS}.

\subsection*{Declarations}
The mathematical results appearing in this announcement were generated with the help of ChatGPT
Astra~6.3. The manuscript was prepared using Claude Opus~5.5 and ChatGPT Astra~6.3. The
authors' contribution at this stage has primarily been restricted to setting the narrative and the overall architecture of the paper. This is a preliminary announcement that the authors intend to develop into a paper.

We thank Joaquim Ortega-Cerdà for sharing his notes and thoughts on the problem.

A Lean~4 formalisation of the main results, together with instructions
for verifying the proofs, is available at \\
\url{https://github.com/karl-mikaelperfekt/bidisc-carlesonmeasures-nehari-lean}.

\section{Outline of the proofs}\label{sec:outline}

The two theorems are proved within one common framework, which we describe
in Section~\ref{sec:frame}. They differ in the choice of weights, and in how
the key estimate is proved for these weights. This is described in
Sections~\ref{sec:frame1} and~\ref{sec:frame2}.

\subsection{The common framework}\label{sec:frame}
Let $N$ be a large integer, and put $M_i=N^i$ and $\rho_i=e^{-1/M_i}$. Let
$\Lambda$ be a finite set of pairs $(i,j)$ of positive integers with
$(i-i')(j-j')<0$ for distinct pairs, so that a large $i$ comes with a small
$j$. Given weights $W_{ij}$ on $\T^2$ with $|W_{ij}|\le1$, we consider the
measure
\[
 \int g\,d\mu=\sum_{(i,j)\in\Lambda}\int_{\T^2}g(\rho_iz,\rho_jw)\,|W_{ij}(z,w)|^2\,dm .
\]
Thus $\mu$ consists of the densities $|W_{ij}|^2$ placed on tori whose radii
are paired in reverse order.

\subhead{The embedding for $H^2$}
Dilation by $\rho_i$ acts on the frequency $t$ roughly as the cut-off at
$t<M_i$. Let $P_i^zP_j^w$ be the orthogonal projection of $H^2$ onto the
polynomials of degree less than $M_i$ in $z$ and less than $M_j$ in $w$.
Then $\mu$ is a Carleson measure for $H^2$ as soon as the square estimate
\begin{equation}\label{principle}
 \sum_{(i,j)\in\Lambda}\|W_{ij}P_i^zP_j^wf\|_2^2\lesssim\|f\|_2^2\qquad(f\in H^2)
\end{equation}
holds.

\subhead{The failures}
Suppose that each $W_{ij}$ varies slowly at the scale of its torus, that is,
its frequencies are much smaller than $M_i$ in $z$ and than $M_j$ in $w$.
Suppose also that $|W_{ij}|\gtrsim1$ on sets which carry
a fixed fraction of the mass of $\mu$, while the union $U$
of these sets has small area. This gives a large lower bound
for the best constant in the open set condition.

In the first construction the weights are holomorphic, and
we can moreover arrange that
\[
 \sum_{(i,j)\in\Lambda}\int_{\T^2\setminus U}
 |W_{ij}|^2\,dm
\]
is small. The function
$F=\sum z^{M_i}w^{M_j}W_{ij}^2$ has asymptotically orthogonal
summands, so $\|F\|_2\lesssim1$. By Cauchy--Schwarz on $U$
and the preceding estimate on its complement, $\|F\|_1$
is small. By the slow variation, $F$ is close to
$e^{-2}z^{M_i}w^{M_j}W_{ij}^2$ on the torus $\rho_i\T\times\rho_j\T$. So
$|F|\gtrsim1$ on a fixed fraction of the mass, and the embedding fails for
$H^1$. The slow variation is essential. Multiplying each $W_{ij}$ by a high
power of $z$ preserves the densities and the square estimate, but makes $F$
small on the tori.

So the weights must have two competing properties. The sets where they are
large must overlap so much that their union is small, and yet the square
estimate \eqref{principle} must hold. Each proof is a choice of weights with
both properties.

\subsection{The weights for Theorem~\ref{main}}\label{sec:frame1}
We take $\Lambda=\{(i,n+1-i):1\le i\le n\}$ and
$W_{ij}=K(B_i(z),B_j(w))$. Here $K(z,w)=(z^n-w^n)/(n(z-w))$ is close to
one near the diagonal $z=w$ and small away from it, and the $B_i$ are finite
Blaschke products, each obtained from the previous one by one more factor
$\beta(z^{M_i})$ with $\beta(0)=r$ (Section~\ref{sec:measure}).
\begin{itemize}
\item \emph{Overlap.} The weight $W_{ij}$ is large on the strip where
$B_i(z)$ is close to $B_j(w)$. The extra Blaschke factors move these strips
around, so that their union has area of order $1/\log n$
(Section~\ref{sec:sets}).
\item \emph{Square estimate.} Against polynomials of low degree, a factor
$\beta(z^{M_k})$ acts as the constant $r$. So the sum of the densities over
$\Lambda$ reduces to a single Poisson average, which is bounded. This gives
\eqref{principle} (Section~\ref{sec:square}).
\end{itemize}
Summing over $n$ then proves Theorem~\ref{main}.

\subsection{The weights for Theorem~\ref{quilt}}\label{sec:frame2}
Here $\Lambda$ is indexed by the leaves $\ell$ of a binary tree of depth
$n+1$, through the positions $(\iota(\ell),\kappa(\ell))$ of $\ell$ in two
depth-first orders of the tree. These pairs are automatically in reverse
order. The weight $W_\ell$ is a product of trigonometric polynomials of mean
$1/2$, one for each ancestor of $\ell$ (Section~\ref{sec:quilt}).
\begin{itemize}
\item \emph{Overlap.} Each factor of $W_\ell$ is large on a set of measure
$1/2$, given by a condition on one block of binary digits. Distinct blocks are
independent, so the set where some path of the tree survives behaves like a
critical branching process. Its area is of order $1/n$, while the total mass
is one. The same independence gives the packing condition with constant
one.
\item \emph{Square estimate.} Put $b=\sum_\ell z^{M_{\iota(\ell)}}w^{M_{\kappa(\ell)}}W_\ell$.
The frequencies of $b\bar f$ near $(M_{\iota(\ell)},M_{\kappa(\ell)})$ come
only from the summand of $\ell$. So the boundedness of the Hankel form
$\Gamma_b$ gives \eqref{principle}. In Section~\ref{sec:hankel} we bound the Hankel form
using Schur's test on a family of subtrees.
\end{itemize}
Finally the weights are at least $1/4$ on the rectangles of $\cR_n$, and the
sub-mean value property turns the estimate on tori into the estimate at the
points $z_R$.

\section{Proof of Theorem~\ref{main}}\label{sec:thm1}

We follow Section~\ref{sec:frame1}. The weights are chosen in
Section~\ref{sec:measure}. The two competing properties of
Section~\ref{sec:frame} are Lemma~\ref{lem:overlap}, on the overlap of the
strips, and Lemma~\ref{lem:square}, the square estimate. They are proved in
Sections~\ref{sec:sets} and~\ref{sec:square}. Section~\ref{sec:end}
completes the proof of Theorem~\ref{main}, and Section~\ref{sec:cor} proves
the four corollaries.

\subsection{The weights}\label{sec:measure}

We seek probability measures $\mu$ of compact support, open sets
$U\subset\T^2$ and bounded holomorphic functions $F$, depending on $n$, with
\begin{align}
 \int |f|^2\,d\mu&\lesssim\|f\|_2^2\qquad(f\in H^2),\label{aim}\\
 |U|+\|F\|_1&\longrightarrow0,\qquad \|F\|_2\lesssim1,\qquad
 \mu\big(S(U)\cap\{|F|>c\}\big)\ge c \label{small}
\end{align}
for an absolute $c>0$. To see the role of overlap, suppose that $n$
orthogonal functions have moduli equal to the indicators of strips
of area $1/n$. Their sum has $L^2$ norm one and hence $L^1$ norm
at most $|U|^{1/2}$, where $U$ is the union. The purpose of $\mu$
is to integrate the summands separately inside the bidisc.

\subhead{Separating the summands}
Fix $n\ge2$. For a large integer $N$ put $M_k=N^k$ and $\rho_k=e^{-1/M_k}$, $1\le k\le n$.
Pair the radii in reverse order, so $a,b\ge1$ and $a+b=n+1$.
On $\rho_a\T\times\rho_b\T$ the monomial $z^{M_a}w^{M_b}$ has
modulus $e^{-2}$. Every other such monomial has modulus at most
$e^{-N}$ there, since one of its indices must be larger.
Thus multiplication by these monomials separates the summands
inside the bidisc without changing their boundary moduli.

\subhead{Concentration on the diagonal}
We need a holomorphic function whose modulus is nearly one in a
thin strip and small away from it. Consider the divided difference
\[
 K(z,w)=\frac{z^n-w^n}{n(z-w)}=\frac1n\sum_{k=0}^{n-1}z^kw^{n-1-k}.
\]
On $\T^2$, $|K|\le\min(1,2/(n|z-w|))$ and $|K|\gtrsim1$ for $|z-w|\le1/n$.
By orthogonality $\int |K|^2\,dm=1/n$, and the pointwise bounds give
$\int |K|^4\,dm\asymp1/n$. Thus we take $K^2$ as the analytic summand
and $|K|^2$ as the density. Putting the same density on all
$n$ tori, however, violates the square estimate. Testing on $K$ gives
$n\int |K|^4\,dm+o(1)\asymp1$ as $N\to\infty$, while $\|K\|_2^2=1/n$.

\subhead{Varying the diagonal}
To prevent $K$ from being large on every strip, replace $z=w$ by
$B_a(z)=B_b(w)$, adding a factor in one variable as we remove one
in the other. Put
\[
 B_1(z)=z,\qquad B_{k+1}(z)=B_k(z)\beta(z^{M_k}),\qquad
 \beta(z)=\frac{r+z}{1+rz},\quad 0<r<1 .
\]
For $r$ close to one the new factor is close to one in $L^2$, since
$\|\beta-1\|_2^2=2(1-r)$. Yet $\beta(z^{M_k})-r\in z^{M_k}H^\infty$,
so low degree tests retain only $r$.
With $K_{ab}=K(B_a(z),B_b(w))$, set
\begin{align}
 \int g\,d\mu&=\sum_{a+b=n+1}\int_{\T^2}
 g(\rho_a z,\rho_b w)\,|K_{ab}|^2\,dm,\label{measure}\\
 F(z,w)&=\sum_{a+b=n+1} z^{M_a}w^{M_b}K_{ab}(z,w)^2 .\label{test}
\end{align}
Each $B_k$ fixes zero, hence preserves $m$. Every torus has mass $1/n$.

\subhead{The choice of $r$}
Test again on $K$. Write $Z_a=B_a(z)\overline{B_b(w)}$ and expand
\begin{equation}\label{modes}
 |K_{ab}|^2=\sum_{|s|<n}c_s Z_a^s,\qquad c_s=(n-|s|)/n^2.
\end{equation}
When testing against $|K|^2$ with $N>n$, only the constant terms of the $n-1$ extra factors
in $Z_a^s$ contribute. Every other term has a frequency of modulus
at least $N$ in one variable. Thus $\int |K|^2 Z_a^s\,dm=c_s r^{(n-1)|s|}$
for $|s|<n$. As the dilations of $K$ converge uniformly to $K$,
\[
 \lim_{N\to\infty}\frac{\int |K|^2\,d\mu}{\|K\|_2^2}
 =\sum_{|s|<n}\left(1-\frac{|s|}{n}\right)^2 r^{(n-1)|s|}.
\]
If $r^n\to1$, each fixed term tends to one, so this test fails.
The overlap estimate below calls for $n\log(1/r)$ bounded.
We take $r=e^{-1/n}$, making the sum bounded by a geometric series.

\subsection{Overlap and the analytic test}\label{sec:sets}

For $0<\delta<1$ let the projected strips have union
\[
 U_\delta=\bigcup_{a+b=n+1}\{(z,w)\in\T^2:|B_a(z)-B_b(w)|<\delta\}.
\]
Fix $n>1/\delta$ and let $N\to\infty$. On each torus consider points
$(\rho_a z,\rho_b w)$ with $|B_a(z)-B_b(w)|\le 1/n$. The set of such
angles has area comparable to $1/n$ and $|K_{ab}|\gtrsim1$ there.

The variation of $B_k$ over a distance $O(1/M_k)$ in $\overline\D$
is $o(1)$, since the powers in its factors are at most $M_k/N$
and $n$ is fixed. Arcs centered at $z,w$ of lengths $1/M_a,1/M_b$
therefore give a rectangle in $U_\delta$. Its box contains
$(\rho_a z,\rho_b w)$ since $1-\rho_k\le1/M_k$.
The same observation applied radially and the separation of the
monomials give, uniformly on $\T^2$,
\[
 F(\rho_a z,\rho_b w)=e^{-2}z^{M_a}w^{M_b}K_{ab}(z,w)^2+o(1).
\]
Summing over the tori gives $\mu(S(U_\delta)\cap\{|F|>c\})\ge c$.

\subhead{The boundary norms}
Replace $\beta$ by Taylor polynomials of degree tending to infinity
with $N$ but of order $o(N)$. The error in $K_{ab}^2$ is uniformly
$o(1)$ and the resulting degrees are $o(M_a),o(M_b)$. The monomials
in \eqref{test} translate the spectra into disjoint rectangles. Thus
\[
 \|F\|_2^2=n\int_{\T^2}|K|^4\,dm+o(1)\le1+o(1).
\]
By Cauchy--Schwarz on $U_\delta$ and the pointwise estimate for $K$
on its complement,
\[
 \|F\|_1\le\|F\|_2\,|U_\delta|^{1/2}
 +\frac4n\int_{|1-\zeta|\ge\delta}\frac{dm(\zeta)}{|1-\zeta|^2}
 \lesssim |U_\delta|^{1/2}+\frac1{n\delta}.
\]

\subhead{The area of the union}
\begin{lemma}\label{lem:overlap}
Let $0<\delta<1$ and $n>1/\delta$. Then
\begin{equation}\label{log}
 \limsup_{N\to\infty}|U_\delta|\le
 \frac{\log 2+1}{\log(2/\delta)} .
\end{equation}
\end{lemma}

\begin{proof}
The function $L(z)=\log(2/|1-z|)$ is large near $1$ and increases
by at most $\log(1/r)$ under dilation by $r^2$. Indeed,
\[
 |1-r^2\zeta|^2=(1-r^2)^2+r^2|1-\zeta|^2,\qquad \zeta\in\T .
\]
To see why the radius $r^2$ occurs, observe that
$Z_{a+1}/Z_a=\beta(z^{M_a})\beta(w^{M_{n-a}})$ and $\beta(0)=r$.

The image of $m$ under $z\mapsto(z,z^N,\ldots,z^{N^{n-1}})$
converges weakly to product Haar measure, by integration of characters.
The same holds for $w$. The boundary of the set defining $U_\delta$
has limiting measure zero since each $Z_a$ is uniform. In the limiting
integral, changing $z$ to $Z_1$ is a rotation with the other coordinates
fixed. The ratios now involve disjoint pairs of the remaining coordinates.

In the limiting product space put $A_a=\{\min_{k\le a}|1-Z_k|\ge\delta\}$
and let $A_0$ be the whole space. Neither $A_a$ nor $Z_a$ depends on the two
coordinates in $Z_{a+1}/Z_a$. Applying the Poisson formula twice gives
\[
 \int_{A_a}L(Z_{a+1})\,dm=\int_{A_a}L(r^2Z_a)\,dm
 \le\int_{A_a}L(Z_a)\,dm+1/n .
\]
On $A_{a-1}\setminus A_a$ we have $L(Z_a)\ge\log(2/\delta)$.
Summing for $1\le a<n$ and using $\int L(Z_1)\,dm=\log2$ yields
\[
 \log(2/\delta)\lim_{N\to\infty}|U_\delta|
 \le\sum_{a=1}^n\int_{A_{a-1}\setminus A_a}L(Z_a)\,dm\le\log2+1 .
\]
This proves the lemma.
\end{proof}

Taking $\delta$ small, then $n$ large
and finally $N$ sufficiently large gives \eqref{small}.

\subsection{The square estimate}\label{sec:square}
The dilation to $\rho_a\T\times\rho_b\T$ suppresses frequencies
above $M_a$ and $M_b$. Cutting off these frequencies allows us to
sum the densities before estimating their contribution.

Let $P_i$ project onto the span of $1,z,\ldots,z^{M_i-1}$. It suffices to prove the following lemma.

\begin{lemma}\label{lem:square}
Let $r=e^{-1/n}$. If $N$ is large depending on $n$, then, with an absolute
constant,
\begin{equation}\label{square}
 \sum_{a+b=n+1}\|K_{ab}P_a^zP_b^w f\|_2^2\lesssim\|f\|_2^2 .
\end{equation}
\end{lemma}

Indeed $\sum_{i=1}^n|e^{-u/M_i}-\ind_{\{u<M_i\}}|^2\lesssim1$ uniformly
in $u\ge0$ by geometric growth on either side of $M_i=u$.
Each radius occurs once per variable. By Parseval the squared
errors from replacing the dilations by projections sum to at most
$C\|f\|_2^2$, and $|K_{ab}|\le1$.

\begin{proof}
\subhead{Testing the densities}
For $a\ge i$ and integers $s\ge0$,
$B_a^s-r^{(a-i)s}B_i^s\in z^{M_i}H^\infty$. Thus against $u\bar v$,
where $u,v$ belong to the range of $P_i^zP_j^w$, we may replace $B_a^s$
by $r^{(a-i)s}B_i^s$, and likewise for conjugates and the second variable.

Here the reverse order of the radii has a second use. Fix $i,j$ with
$d=n+1-i-j\ge0$. Every pair in our sum with $a\ge i$, $b\ge j$ satisfies
$(a-i)+(b-j)=d$. All $d+1$ pairs therefore give the same integral
in \eqref{modes}. Hence
\begin{equation}\label{count}
 \sum_{\substack{a+b=n+1\\ a\ge i,\ b\ge j}}\int |K_{ab}|^2 u\bar v\,dm
 =\int C_{ij}u\bar v\,dm ,
\end{equation}
where
\[
 C_{ij}=(d+1)\sum_{|s|<n}c_s r^{d|s|}(B_i\overline{B_j})^s .
\]
For $d>0$ the sum is the Poisson extension of $|K(\cdot,1)|^2$
at $r^d B_i\overline{B_j}$. Since $1-r^d\asymp d/n$ for $1\le d<n$,
\[
 0\le C_{ij}\le \frac{d+1}{n}\,\frac{1+r^d}{1-r^d}\lesssim1 .
\]
For $d=0$ we have $C_{ij}=|K_{ij}|^2\le1$.

\subhead{Expansion of the square}
Put $D_i=P_i-P_{i-1}$
with $P_0=0$, so that
\[
 P_a^z P_b^w f=\sum_{i\le a,\,j\le b}D_i^zD_j^w f .
\]
If both indices of one term are strictly larger than those of another,
the pairing against $|K_{ab}|^2$ vanishes. Indeed, multiply the term
with larger indices by a Fourier mode in \eqref{modes}. In at least one
variable the multiplier is analytic and cannot lower its frequencies. It remains to treat pairs sharing an index and pairs in opposite order.

\subhead{A common index}
Fix $i$ and put $g=D_i^z f$. Summing first in the
second variable and making the above replacement in $z$ alone gives
\[
 \sum_{b=1}^{n+1-i}\int q_b |P_b^w g|^2\,dm,\qquad
 q_b=\sum_{|s|<n} c_s r^{(a-i)|s|}(B_i\overline{B_b})^s,\quad a=n+1-b .
\]
For fixed $z\in\T$ the densities $0\le q_b\le1$ on $|w|=\rho_b$ define a
Carleson measure on the disc. Indeed, for $\deg p<M_j$, the replacement
in $w$ gives
\[
 \sum_{b=j}^{n+1-i}\int_\T q_b |p|^2\,dm
 =\int_\T C_{ij}|p|^2\,dm\lesssim\|p\|_2^2.
\]
If $\rho_j$ is the first circle meeting the Carleson square over an arc $J$
centered at $\xi$, then $M_j\gtrsim|J|^{-1}$. Take
$p(w)=L^{-1/2}\sum_{k=0}^{L-1}(\bar\xi w)^k$ with
$L=\lceil c/|J|\rceil\le M_j$ for small absolute $c$.
Since $|p|^2\gtrsim|J|^{-1}$ on $J$, the square has mass $O(|J|)$.
Thus the disc Carleson embedding theorem gives
\[
 \sum_{b=1}^{n+1-i}\int_\T q_b(w)|g(z,\rho_b w)|^2\,dm(w)
 \lesssim \int_\T|g(z,w)|^2\,dm(w).
\]
Since $q_b\le1$, we can replace the dilations by $P_b^w$ as before,
then integrate in $z$ to obtain a bound $C\|g\|_2^2$.
Sum in $i$ and interchange the variables. Only the nonnegative diagonal
is counted twice.

\subhead{Pairs in opposite order}
To separate the last factor of $B_i$ from the earlier ones we leave
a gap of one frequency interval. By the triangle inequality we may
prove \eqref{square} separately for the four choices of the parities of
$i,j$ in $D_i^zD_j^w f$.

Assume henceforth that $f$ has only blocks of the chosen parities.
For the pair $(i,l),(k,j)$ with $k<i$ and $l<j$ this gives
$k\le i-2$, $l\le j-2$. Summing in $k,l$ gives by \eqref{count}
twice the real part of
\[
 \int C_{ij}u\bar v\,dm,\qquad
 u=D_i^z P_{j-2}^w f,\qquad v=P_{i-2}^z D_j^w f.
\]
Here $i,j\ge3$ and $i+j\le n+1$. Only the modes $(\overline{B_i} B_j)^s$, $s>0$, can lower the $z$ frequencies
of $u$.

For fixed $s$ the coefficients in any row or column sum to at most
\[
 \frac1n\sum_{d\ge0}(d+1)e^{-ds/n}
 =\frac1{n(1-e^{-s/n})^2}\lesssim\frac n{s^2},\qquad 1\le s<n .
\]
In $\langle\overline{B_i}^{\,s}u,\overline{B_j}^{\,s}v\rangle$
we may project the first factor by $P_{i-2}^z$ and the second by
$P_{j-2}^w$, since the projections commute and each fixes the
opposite factor. Consequently
\[
 2|\langle\overline{B_i}^{\,s}u,\overline{B_j}^{\,s}v\rangle|
 \le\|P_{i-2}^z(\overline{B_i}^{\,s}D_i^z f)\|_2^2
   +\|P_{j-2}^w(\overline{B_j}^{\,s}D_j^w f)\|_2^2 .
\]
Summing the first term along rows and the second along columns
leaves
\[
 \sum_{i=3}^n\sum_{s=1}^{n-1}
 \frac{n}{s^2}\|P_{i-2}^z(\overline{B_i}^{\,s}D_i^z f)\|_2^2
\]
and its counterpart in $w$, up to an absolute factor. By orthogonality
it remains to prove
\begin{equation}\label{last}
 \sum_{s=1}^{n-1}\frac n{s^2}\|P_{i-2}(\overline{B_i}^{\,s}h)\|_2^2
 \lesssim\|h\|_2^2,\qquad h\in H^2(\D),\quad P_{i-1}h=0.
\end{equation}

\subhead{The last Blaschke factor}
Write $B_i=B_{i-1}\gamma$ with $\gamma=\beta(z^{M_{i-1}})$.
For $\deg p<M_{i-2}$ and $\|p\|_2=1$, the function $B_{i-1}^s p$
has norm one and distance $o(1)$ from the range of $P_{i-1}$.
Indeed, as in Section~\ref{sec:sets}, approximate $B_{i-1}^s$ uniformly by polynomials
of degree $o(M_{i-1})$. Pairing with $\bar\gamma^s h$ gives
\[
 \|P_{i-2}(\overline{B_i}^{\,s}h)\|_2
 \le\|P_{i-1}(\bar\gamma^s h)\|_2+o(1)\|h\|_2.
\]
For fixed $n$ the errors vanish uniformly in $i,s$ as $N\to\infty$.

Estimating each $s$ separately would lose a logarithm. Indeed,
subtracting the constant term of $\gamma^s$ gives a function of
squared norm $1-r^{2s}\asymp s/n$. Instead we use the same
orthogonal system for all the differences,
\[
 \gamma^s-r^s=\sqrt{1-r^2}\sum_{k=0}^{s-1}r^{s-1-k}e_k,\qquad
 e_k=\frac{(\gamma-r)\gamma^k}{\sqrt{1-r^2}} .
\]
Indeed $\int\gamma^l\,dm=r^{|l|}$ for $l\in\mathbb Z$ gives
$\int | \gamma-r|^2\gamma^l\,dm=(1-r^2)\ind_{\{l=0\}}$.
Thus the $e_k$ are orthonormal. So are $z^a e_k$, $0\le a<M_{i-1}$,
by their distinct frequency residues for distinct $a$. Since
$P_{i-1}h=0$ and $n(1-r^2)\le2$, we obtain
\[
 \sqrt n\,\|P_{i-1}(\bar\gamma^s h)\|_2
 \le \sqrt2\sum_{k=0}^{s-1}\|P_{i-1}(\bar e_k h)\|_2 .
\]
Hardy's inequality for partial sums and Bessel's inequality now give
\[
 \sum_{s=1}^{n-1}\frac n{s^2}\|P_{i-1}(\bar\gamma^s h)\|_2^2
 \le 8\sum_{k\ge0}\|P_{i-1}(\bar e_k h)\|_2^2\le 8\|h\|_2^2.
\]
This proves \eqref{last} for $N$ sufficiently large depending on $n$,
and hence the uniform bound \eqref{aim}.
\end{proof}

\subsection{Completion of the proof}\label{sec:end}

Recall from Sections~\ref{sec:measure}--\ref{sec:square} that for every
$n$ there are a probability measure $\mu$ of compact support in $\D^2$, an
open set $U\subset\T^2$ and a bounded holomorphic function $F$ with
\[
 \int|f|^2\,d\mu\lesssim\|f\|_2^2\quad(f\in H^2),\qquad
 \|F\|_2\lesssim1,\qquad
 \mu\big(S(U)\cap\{|F|>c\}\big)\ge c,
\]
and with $|U|+\|F\|_1\to0$ as $n\to\infty$. We give these measures summable
weights and amplify the functions to compensate for the loss of mass. Put
\[
 \nu=\sum_{k\ge1}2^{-k}\mu_k,\qquad G=\sum_{k\ge1}A_kF_k .
\]
We choose the triples $(\mu_k,U_k,F_k)$ among the above so that on the
support of $\mu_k$ the $k$th term of $G$ dominates wherever $|F_k|>c$.

Indeed, having chosen the preceding terms, take $A_k\ge k^k$ so large that
\[
 1+\sum_{j<k} A_j\|F_j\|_\infty\le c A_k/2 .
\]
Now choose the next triple with
\[
 |U_k|+\|F_k\|_1\le A_k^{-k},\qquad
 |A_k F_k|\le 2^{-k}\quad\text{on }\bigcup_{j<k}\operatorname{supp}\mu_j .
\]
This is possible since the $H^1$ norm controls point evaluations
uniformly on compact sets.

Since $\|A_kF_k\|_1\le A_k^{1-k}$, the series converges in $H^1$ and
locally uniformly. On $\operatorname{supp}\mu_k$ the tail has modulus at
most one, so $|G|\ge c A_k/2$ wherever $|F_k|>c$ there. Consequently
\[
 \int |G|\,d\nu\ge c2^{-k}\cdot c A_k/2\longrightarrow\infty .
\]

For the harmonic example take the product Poisson integral $u$ of
$\sum A_k\ind_{U_k}$. Its boundary values belong to $L^2$, since
$\|A_k\ind_{U_k}\|_2\le A_k^{1-k/2}$, so $u\in h^2$. Since the harmonic
measure of $I$ is bounded below by an absolute constant throughout
$S(I)$, we have $u\gtrsim A_k$ on $S(U_k)$. As $\mu_k(S(U_k))\ge c$, this
gives $\int |u|^2\,d\nu=\infty$.

Finally, the embeddings into $L^2(\mu_k)$ are uniformly bounded. On the
first $j$ supports the embedding is compact by Montel's theorem. The tail
has embedding norm $O(2^{-j/2})$. This proves
Theorem~\ref{main}.\hfill$\square$

\subsection{Proofs of the corollaries}\label{sec:cor}

\subhead{Failure of Nehari's theorem}
Let $\nu$ and $G$ be as in Theorem~\ref{main}, and choose analytic
polynomials $p_n$ converging to $G$ in $H^1$. By Fatou's lemma,
\[
 \int_{\D^2}|p_n|\,d\nu\longrightarrow\infty.
\]
By the uniform boundedness principle, there is a function
$\psi\in L^\infty(\nu)$ such that
\[
 \sup_n\left|\int_{\D^2}p_n\bar\psi\,d\nu\right|=\infty.
\]
On the other hand, the Hankel form
\[
 \Gamma(f,g)=\int_{\D^2}fg\bar\psi\,d\nu
\]
is bounded on $H^2\times H^2$, by Cauchy--Schwarz and
the fact that $\nu$ is Carleson for $H^2$. By the Riesz representation theorem applied
to $\Gamma(\cdot,1)$, we have $\Gamma=\Gamma_b$ for some
$b\in H^2$. If $b=P_+\varphi$ for some $\varphi\in L^\infty(\T^2)$,
then
\[
 |\Gamma(p_n,1)|\le \|\varphi\|_\infty\|p_n\|_1,
\]
a contradiction.\hfill$\square$

\subhead{Failure for product BMO}
Let $b$ be as in the previous paragraph. By the duality theorem of Chang and Fefferman \cite{CF},
every $b\in\mathrm{BMO}(\T^2)$ admits a decomposition
\[
 b=\varphi_0+H_1\varphi_1+H_2\varphi_2+H_1H_2\varphi_3,
 \qquad \varphi_j\in L^\infty(\T^2),
\]
where $H_j$ denotes the Hilbert transform in the $j$th
variable. Let $E_1$ and $E_2$ be the averages in the first and the second variable.
On the frequencies of $H^2$ the Hilbert transform in the $k$th variable acts
as $-i(I-E_k)$, so $P_+H_1=-iP_+(I-E_1)$, $P_+H_2=-iP_+(I-E_2)$ and
$P_+H_1H_2=-P_+(I-E_1)(I-E_2)$. The operators $E_k$ preserve $L^\infty$. So if
$b\in\mathrm{BMO}(\T^2)$, applying $P_+$ to the decomposition gives
$b=P_+\varphi$ with $\varphi\in L^\infty(\T^2)$. This contradicts the choice of $b$.\hfill$\square$

\subhead{Failure of weak factorization}
For $F=\sum g_kh_k$ as in the definition, Cauchy--Schwarz and the $H^2$
embedding give
\[
 \int |F|\,d\nu\le\sum_k\|g_k\|_{L^2(\nu)}\|h_k\|_{L^2(\nu)}
 \lesssim\sum_k\|g_k\|_2\|h_k\|_2 .
\]
So every such sum lies in $L^1(\nu)$, while $G\in H^1$ and
$\int |G|\,d\nu=\infty$.\hfill$\square$

\subhead{The rectangle condition and $H^2$}
Here we explain why the rectangle condition does not imply the embedding for $H^2$.
The argument is due to Chalmoukis and Dayan \cite[Lemma~3.2]{CD}, and we
outline it for $p=2$. It combines Carleson's construction with a
symmetrization. First, we show that for symmetric measures the embeddings
for $H^2$ and $h^2$ are equivalent. Let $\sigma(z,w)=(z,\bar w)$. Splitting the frequencies of $u\in h^2$
according to their signs in each variable gives an orthogonal sum
\[
u=f_1+\overline{f_2}+f_3\circ\sigma+\overline{f_4\circ\sigma},\qquad f_k\in H^2 .
\]
If $\nu$ is a $\sigma$-invariant Carleson measure for $H^2$, then
$\int|f_3\circ\sigma|^2\,d\nu=\int|f_3|^2\,d\nu\lesssim\|f_3\|_2^2$, and likewise
for the other terms. So $\nu$ is a Carleson measure for $h^2$, and by Chang's
theorem it satisfies the open set condition.

Next, we symmetrize Carleson's construction. Let $\nu_k$ be the measure of Carleson's construction \eqref{carlesonsets}
with $\varepsilon=4^{-k}$, and put
\[
\nu=\sum_{k\ge1}2^{-k}\big(\nu_k+\nu_k\circ\sigma\big).
\]
Since $\sigma$ maps $S(I\times J)$ onto $S(I\times\bar J)$, where $\bar J$ is
the reflected arc, $\nu$ satisfies the rectangle condition with constant
two. Its constant in the open set condition is at least
$2^{-k}4^k$ for every $k$. Since $\nu$ is $\sigma$-invariant, it is not a
Carleson measure for $H^2$.

\subhead{Other exponents}
We determine the exponents for which the measure $\nu$ of Theorem~\ref{main} is a Carleson measure. It is one for $H^p$ exactly when $p\ge2$, and for $h^p$ for no $1\le p<\infty$.
For $1<p<2$, H\"older's inequality gives
$\|F_k\|_p^p\le \|F_k\|_1^{2-p}\|F_k\|_2^{2p-2}\lesssim A_k^{-k(2-p)}$, so
$\|A_kF_k\|_p^p\lesssim A_k^{p-k(2-p)}$. Hence the series for $G$ converges
in every $H^p$, $1\le p<2$. The lower bound
above becomes $\int|G|^p\,d\nu\ge c2^{-k}(cA_k/2)^p$, which tends to
infinity for every $p\ge1$ since $A_k\ge k^k$. Similarly $u\in h^p$ and
$\int|u|^p\,d\nu=\infty$ for every $1\le p<\infty$. On the other hand, the
embeddings into $L^p(\mu_k)$ are uniformly bounded for each $2\le p<\infty$.
Apply the $H^2$ estimate to powers for even integers, then compose with the
product Riesz projection and interpolate between successive even integers
\cite[Lemma~3.4]{CD}. Hence $H^p\hookrightarrow L^p(\nu)$ compactly for
$2\le p<\infty$, while $H^p\not\subset L^p(\nu)$ for $1\le p<2$ and
$h^p\not\subset L^p(\nu)$ for $1\le p<\infty$.

\subhead{Failure of the open set condition for $H^1$}
We prove Corollary~\ref{H1open} by interpolation. Let $C_n$ be the
best constant in \eqref{open} for the measure $\nu_n$ of
Theorem~\ref{quilt}. Since $\nu_n$ has finite support, $C_n<\infty$.
On the other hand, there is an open set $U_n$ containing the closures
of all the rectangles in $\cR_n$ with $|U_n|\lesssim 1/n$. Since
$\nu_n(S(U_n))=1$, it follows that $C_n\gtrsim n$.

Put $\lambda_n=C_n^{-1}\nu_n$. The best constant in \eqref{open}
for $\lambda_n$ is thus one. We claim that
\[
 \int_{\D^2}|f|\,d\lambda_n\lesssim C_n^{-1/3}\|f\|_1
 \qquad(f\in H^1).
\]
Indeed, for an analytic polynomial $f$, the function $|f|^{1/4}$
is dominated by the product Poisson extension of its boundary values.
Hence Chang's theorem \cite{Ch} gives
\[
 \int_{\D^2}|f|^{1/2}\,d\lambda_n
 \lesssim\int_{\T^2}|f|^{1/2}\,dm.
\]
Thus the embeddings $H^{1/2}\hookrightarrow L^{1/2}(\lambda_n)$
are uniformly bounded, whereas the norms of the embeddings
$H^2\hookrightarrow L^2(\lambda_n)$ are $O(C_n^{-1/2})$ by
Theorem~\ref{quilt}. Here $H^{1/2}$ denotes the closure of the
analytic polynomials in $L^{1/2}(\T^2)$.

The couple $(H^{1/2},H^2)$ is $K$-closed in
$(L^{1/2}(\T^2),L^2(\T^2))$, see \cite[Theorem~5]{Bor}.
Consequently, the real interpolation identities
\[
 (H^{1/2},H^2)_{2/3,1}=H^1,\qquad
 (L^{1/2}(\lambda_n),L^2(\lambda_n))_{2/3,1}
 =L^1(\lambda_n)
\]
give the claim.

Finally, put
\[
 \nu=\sum_{k\ge1} k\,\lambda_{2^k}.
\]
This is a Carleson measure for $H^1$ since
$\sum_{k\ge1}kC_{2^k}^{-1/3}\lesssim
\sum_{k\ge1}k2^{-k/3}<\infty$.
Yet the best constant in \eqref{open} for the $k$th summand
alone is $k$.\hfill$\square$

\section{Proof of Theorem~\ref{quilt}}\label{sec:quilt}

The rectangles are the dyadic rectangles on which a condition on binary
digits holds at every vertex of a path in a binary tree. Independence of
disjoint blocks of digits gives the normalization, the packing condition and
the area of the union. The Carleson estimate follows the framework of Section~\ref{sec:frame},
with weights that are products along the paths of the tree. Their square
estimate is Lemma~\ref{lem:tree} below. It is proved in
Section~\ref{sec:hankel} by means of a bounded Hankel form. The rectangles
are constructed in Section~\ref{sec:tree}, their overlap is
Lemma~\ref{lem:quiltoverlap} in Section~\ref{sec:quiltoverlap}, and the
Carleson estimate is proved in Section~\ref{sec:quiltcarleson}.

Fix $n\ge1$. Let $q$ and $N>q$ be powers of two, and recall $M_i=N^i$ and
$\rho_i=e^{-1/M_i}$. We choose $q$, then a degree $D$, and $N$ last.
Everything up to \eqref{lower} holds for every power of two $N>q$. Write
$e(t)=e^{2\pi it}$, identify $\T$ with $[0,1)$ through $x\mapsto e(x)$, and
use terminating binary expansions. Dyadic arcs are the images of dyadic
intervals.

\subsection{The tree and the rectangles}\label{sec:tree}

\subhead{The tree}
Consider the full binary tree of depth $n+1$, with vertex set $\cV$ and set
of leaves $\cL$. Write $\dep(v)$ for the depth of $v$, the root having
depth $0$, and $\anc(v)$ for the set of strict ancestors of $v$. Number
$\cV$ by $0,\dots,\#\cV-1$ in two preorder traversals $\iota$ and $\kappa$.
Both visit a vertex before its subtrees. The traversal $\iota$ visits the
left subtree first, and $\kappa$ the right one. Thus a strict ancestor
precedes a vertex in both orders, and two incomparable vertices occur in
opposite orders. In particular a vertex which precedes another in both
orders is its ancestor. Every subtree is an interval in each order. Finally
$\iota(\ell)+\kappa(\ell)=\#\cV+n$ for every leaf $\ell$, since its $n+1$
strict ancestors precede it in both orders and the other vertices in
exactly one.

\subhead{The rectangles}
For a vertex $v$ with $1\le\dep(v)\le n$ put
\[
 \sigma_v(x)=\lfloor q\{M_{\iota(v)}x\}\rfloor,\qquad
 \tau_v(y)=\lfloor q\{M_{\kappa(v)}y\}\rfloor,
\]
where $\{\cdot\}$ is the fractional part. So $\sigma_v(x)$ is formed by the
$\log_2q$ binary digits of $x$ after position $\iota(v)\log_2N$, and
similarly for $\tau_v(y)$. Since $q<N$, these blocks are disjoint for
distinct vertices, and so the $\sigma_v$ and $\tau_v$ are independent and
uniform on $\{0,\dots,q-1\}$. Let $E_v$ be the set where $\sigma_v-\tau_v$
is congruent modulo $q$ to an integer in $[-q/4,q/4)$. The sets $E_v$ are
independent with $|E_v|=1/2$.

For a vertex $u$ of depth $n$ let $\ell_u$ be its left child, and let $E^u$
be the intersection of the $E_v$ over the $n$ vertices $v\ne$ root on the
path to $u$. These $v$ precede $\ell_u$ in both orders, so their blocks end
before positions $\iota(\ell_u)\log_2N$ and $\kappa(\ell_u)\log_2N$. Hence
$E^u$ is a union of dyadic rectangles with sides $1/M_{\iota(\ell_u)}$ and
$1/M_{\kappa(\ell_u)}$, and $\cR_n$ consists of these rectangles for all $u$
of depth $n$. They have equal area since $\iota(\ell)+\kappa(\ell)$ does not
depend on $\ell$. Since $|E^u|=2^{-n}$ and there are $2^n$ vertices of depth
$n$, $\sum_{R\in\cR_n}|R|=1$.

\subsection{Overlap}\label{sec:quiltoverlap}

\begin{lemma}\label{lem:quiltoverlap}
The family $\cR_n$ satisfies $\sum_{R\in\cR_n,\,R\subseteq Q}|R|\le|Q|$ for every
dyadic rectangle $Q$, and $|\bigcup_{R\in\cR_n}R|\le4/(n+4)$.
\end{lemma}

\begin{proof}
\subhead{Packing}
Let $Q=I\times J$ be dyadic, and let $\cV_Q$ be the set of $u$ of depth $n$
with $M_{\iota(\ell_u)}\ge1/|I|$ and $M_{\kappa(\ell_u)}\ge1/|J|$. Only for
$u\in\cV_Q$ can rectangles of $E^u$ lie in $Q$. The vertices $v$ of depths
$1,\dots,n$ with $M_{\iota(v)}<1/|I|$ and $M_{\kappa(v)}<1/|J|$ precede every
such $\ell_u$ in both orders, so they are common ancestors. If there are $j$
of them, the deepest has depth at least $j$, and $\#\cV_Q\le2^{n-j}$. For
$u\in\cV_Q$, each of the other $n-j$ vertices $v$ on the path to $u$ has a
block of digits which $Q$ leaves free. Conditionally on $Q$ and on all other
digits, these blocks are independent and uniform, so the $n-j$ conditions
$E_v$ are independent of probability $1/2$. Hence $|E^u\cap Q|\le2^{j-n}|Q|$,
and
\[
 \sum_{\substack{R\in\cR_n\\ R\subseteq Q}}|R|
 =\sum_{u\in\cV_Q}|E^u\cap Q|\le|Q|.
\]

\subhead{The area of the union}
For a vertex $v$ of depth $n-i$ let $\eta_i$ be the measure of the set where
some path from $v$ to depth $n$ meets only sets $E_{v'}$ containing the
point, for $v'\ne v$ on the path. By independence $\eta_0=1$ and
$\eta_{i+1}=1-(1-\eta_i/2)^2$, considering the two children of $v$. So
$1/\eta_{i+1}\ge1/\eta_i+1/4$, and $|\bigcup_{R\in\cR_n}R|=\eta_n\le4/(n+4)$.
\end{proof}

\subsection{The Carleson estimate}\label{sec:quiltcarleson}

\subhead{The weights}
Let $p_v=1/2$ at the root. At the other vertices of depth at most $n$ let
$p_v=p$ be the $D$th Fej\'er mean of $\ind_{I_0}/(2|I_0|)$, where
$I_0=\{e(t):|t|<1/4+2/q\}$, with $|t|$ the distance to the nearest integer.
Then $p$ is a trigonometric polynomial of degree at most $D$, with
$0\le p\le1$ and mean value $1/2$, since $2|I_0|=1+8/q$. For a leaf $\ell$ put
\begin{equation}\label{tree}
 W_\ell(z,w)=\prod_{v\in\anc(\ell)}p_v\big(z^{M_{\iota(v)}}\bar w^{M_{\kappa(v)}}\big).
\end{equation}
On $E_v$ we have $|M_{\iota(v)}x-M_{\kappa(v)}y|<1/4+1/q$ modulo $1$, by the
definition of $\sigma_v$ and $\tau_v$. As $D\to\infty$, $p\to(1+8/q)^{-1}$
uniformly on the arc $\{e(t):|t|\le1/4+1/q\}$, since the Fej\'er kernel is a
positive approximate identity. Take $q$ so large that $(1+8/q)^n<2$, and
then $D$ so large that $p^n\ge1/2$ on this arc. Since $W_{\ell_u}$ is $1/2$
times the product of $p$ over the $n$ vertices defining $E^u$,
\begin{equation}\label{lower}
 W_{\ell_u}\ge\tfrac14\quad\text{on }E^u .
\end{equation}

\begin{lemma}\label{lem:tree}
Let $p_v$, $v\in\cV\setminus\cL$, be trigonometric polynomials of degree at
most $D$ with $0\le p_v\le1$ and mean value $1/2$, and define $W_\ell$ by
\eqref{tree}. If $N$ is large depending on $n$ and $D$, then
\[
 \sum_{\ell\in\cL}\int_{\T^2}\big|f\big(\rho_{\iota(\ell)}^{\theta}z,\rho_{\kappa(\ell)}^{\theta'}w\big)\big|^2\,W_\ell^2\,dm\lesssim\|f\|_2^2\qquad(f\in H^2),
\]
with an absolute constant, uniformly in $\theta,\theta'\in[1/4,2]$.
\end{lemma}

\subhead{Point evaluations}
Let $R=I\times J\in\cR_n$. Then $|I|\le1/N$ is small. Since
$1-|z_I|=|I|/2+O(|I|^2)$ and $1-\rho^\theta=\theta|I|+O(|I|^2)$ for
$\rho=e^{-|I|}$, the disc of radius $|I|/8$ about $z_I$ lies in
$\{e^{-\theta|I|}\zeta:\zeta\in I,\ 1/4<\theta<2\}$. There, planar area is
comparable to $|I|\,d\theta\,|d\zeta|$. The sub-mean value property in each
variable therefore gives
\[
 |R|\,|f(z_R)|^2\lesssim\int_{1/4}^2\int_{1/4}^2\int_R
 \big|f(e^{-\theta|I|}z,e^{-\theta'|J|}w)\big|^2\,dm\,d\theta\,d\theta' .
\]
For $R\subseteq E^u$ we have $|I|=1/M_{\iota(\ell_u)}$ and
$|J|=1/M_{\kappa(\ell_u)}$. Sum over these disjoint rectangles, use
\eqref{lower}, sum over $u$, add the other leaves and apply
Lemma~\ref{lem:tree}. This gives
$\sum_{R\in\cR_n}|R|\,|f(z_R)|^2\lesssim\|f\|_2^2$ and proves
Theorem~\ref{quilt}.\hfill$\square$

\section{Proof of Lemma~\ref{lem:tree}}\label{sec:hankel}

Put
\[
 b=\sum_{\ell\in\cL}z^{M_{\iota(\ell)}}w^{M_{\kappa(\ell)}}W_\ell .
\]
The lemma follows from two estimates. The first is the square estimate of Section~\ref{sec:frame2}.
For $\ell\in\cL$ let $P_\ell$ be the Fourier projection onto the frequencies
in $[0,M_{\iota(\ell)}/8)\times[0,M_{\kappa(\ell)}/8)$. Then
\begin{equation}\label{hankelsquare}
 \sum_{\ell\in\cL}\|W_\ell P_\ell f\|_2^2\lesssim\big(1+\|\Gamma_b\|_{H^2\to H^2}^2\big)\|f\|_2^2\qquad(f\in H^2).
\end{equation}
The second estimate was communicated to us by Joaquim Ortega-Cerd\`a.
We give a self-contained proof in Section~\ref{sec:treebound}. If $N$ is large depending on $n$ and $D$, then
\begin{equation}\label{hankelbound}
 \|\Gamma_b\|_{H^2\to H^2}\lesssim1 .
\end{equation}
Given these, the lemma follows as at the start of Section~\ref{sec:square}.
Indeed $\sum_i|e^{-\theta t/M_i}-\ind_{\{t<M_i/8\}}|^2\lesssim1$ uniformly in
$t\ge0$ and $\theta\in[1/4,2]$, distinct leaves have distinct $\iota(\ell)$
and distinct $\kappa(\ell)$, and $W_\ell\le1$. So by Parseval the dilations
in the lemma may be replaced by the projections $P_\ell$.

\subsection{From the Hankel form to the square estimate}
Let $H_bf=P_+(b\bar f)$, so that $\|H_b\|=\|\Gamma_b\|_{H^2\to H^2}$. Each
ancestor $v$ of $\ell$ contributes frequencies of modulus at most
$DM_{\iota(v)}$ to $W_\ell$ in the first variable, and the $\iota(v)$ are
distinct and less than $\iota(\ell)$. So for $N\ge16D$ the spectrum of $W_\ell$
lies in
\[
 [-M_{\iota(\ell)}/8,M_{\iota(\ell)}/8]\times[-M_{\kappa(\ell)}/8,M_{\kappa(\ell)}/8].
\]

Fix $\ell$ and write $b_\ell=z^{M_{\iota(\ell)}}w^{M_{\kappa(\ell)}}W_\ell$.
Let $R_\ell$ project onto the frequencies in
$[M_{\iota(\ell)}/2,2M_{\iota(\ell)}]\times[M_{\kappa(\ell)}/2,2M_{\kappa(\ell)}]$,
and $S_\ell$ onto those in
$[0,M_{\iota(\ell)}]\times[0,M_{\kappa(\ell)}]$ outside the range of $P_\ell$.
We claim that
\[
 R_\ell H_bf=b_\ell\overline{P_\ell f}+R_\ell P_+\big(b_\ell\overline{S_\ell f}\big).
\]
Another leaf $\ell'$ precedes $\ell$ in one of the two orders, so $b_{\ell'}\bar f$
has frequencies below $M_{\iota(\ell)}/2$ in the first variable or below
$M_{\kappa(\ell)}/2$ in the second. The frequencies of $f$ outside
$[0,M_{\iota(\ell)}]\times[0,M_{\kappa(\ell)}]$ do not contribute either.
Finally $b_\ell\overline{P_\ell f}$ has spectrum in
$[\frac34M_{\iota(\ell)},\frac98M_{\iota(\ell)}]\times[\frac34M_{\kappa(\ell)},\frac98M_{\kappa(\ell)}]$,
where $R_\ell P_+$ is the identity. This proves the claim.

Since $|b_\ell|\le1$, the claim gives
$\|W_\ell P_\ell f\|_2\le\|R_\ell H_bf\|_2+\|S_\ell f\|_2$. The ranges of the
$R_\ell$ are orthogonal, and each frequency lies in the ranges of at most
two $S_\ell$, one through each variable. This proves \eqref{hankelsquare}.

\subsection{The Hankel form is bounded} \label{sec:treebound}
We replace $M_{\iota(v)}x$ and $M_{\kappa(v)}y$ by independent variables. The
frequencies then become vectors indexed by $\cV$, ordered lexicographically
by $\iota$ and by $\kappa$. In this model a Schur test over subtrees bounds
the Hankel form, and a large base $N$ transfers the bound back.

\subhead{Independent variables}
Let $x=(x_v)_{v\in\cV}$ and $y=(y_v)_{v\in\cV}$ be variables in
$(\mathbb R/\Z)^{\cV}$ with Haar measure, and put
\[
 \widetilde W_u=\prod_{v\in\anc(u)}p_v\big(e(x_v-y_v)\big),\qquad
 b_0=\sum_{\ell\in\cL}e(x_\ell+y_\ell)\,\widetilde W_\ell .
\]
Frequencies are pairs $(\alpha,\beta)\in\Z^{\cV}\times\Z^{\cV}$. Write
$\alpha>_\iota0$ if $\alpha\ne0$ and its nonzero entry $\alpha_v$ with the
largest $\iota(v)$ is positive, and define $>_\kappa$ likewise. These are
total orders compatible with addition. Let $\cC$ be the cone of
$(\alpha,\beta)$ with $\alpha\ge_\iota0$ and $\beta\ge_\kappa0$, and $\cH$ the
space of $L^2$ functions with spectrum in $\cC$. For $u\in\cV$ let $Q_u$ be
the Fourier projection onto the $(\alpha,\beta)\in\cC$ with $\alpha_v=0$ for
$\iota(v)\ge\iota(u)$ and $\beta_v=0$ for $\kappa(v)\ge\kappa(u)$.

\subhead{The weighted estimate}
We show that
\begin{equation}\label{ordered}
 \sum_{\ell\in\cL}\int\widetilde W_\ell\,|Q_\ell F|^2\lesssim\|F\|_2^2\qquad(F\in\cH).
\end{equation}
Multiplication by $\widetilde W_u$ and the projections $Q_u$ preserve
$\gamma=\alpha+\beta$, since $\widetilde W_u$ depends only on the differences
$x_v-y_v$. So we may fix $\gamma$ and add the condition $\alpha+\beta=\gamma$
to each $Q_u$. Let $\mathcal Z=\{v:\gamma_v\ne0\}$, and let $\cU$ be the set
of roots of the maximal subtrees disjoint from $\mathcal Z$. Leaves in
$\mathcal Z$ have $Q_\ell F=0$, and every other leaf lies below exactly one
$u\in\cU$.

For such $\ell$ and $u$ we have $Q_\ell F=Q_uF$. Indeed, take a frequency in
the range of $Q_\ell$. Outside the subtree of $u$ the conditions of $Q_u$
hold, since the subtree is an interval in both orders. Inside it
$\alpha_v=-\beta_v$. Off the path from $u$ to $\ell$ a vertex follows $\ell$
in one order, so both entries vanish. On the path, the deepest nonzero pair
would carry the last nonzero entry of $\alpha$ in $\iota$ and of $\beta$ in
$\kappa$, so both would be positive, which is impossible. Since $Q_uF$ does
not depend on the variables of the subtree, and each $p_v$ has mean $1/2$,
summing over the $2^{n+1-\dep(u)}$ leaves below $u$ gives
\[
 \sum_{\ell\in\cL}\int\widetilde W_\ell\,|Q_\ell F|^2=\sum_{u\in\cU}\|A_uF\|_2^2,
 \qquad A_uF=\widetilde W_u^{1/2}Q_uF .
\]

For distinct $u,v\in\cU$ let $s$ and $t$ be the numbers of vertices strictly
between $u$, respectively $v$, and their last common ancestor. Then
$\|A_uA_v^*\|\le2^{-(s+t)/2}$. Indeed $Q_uQ_v$ is a projection. Say $u$ is
on the left. The $s$ vertices above $u$ follow $v$ in $\kappa$, so the range
of $Q_uQ_v$ does not depend on $y$ there, and integrating these factors of
$\widetilde W_u$ gives $2^{-s}$. Likewise the $t$ vertices above $v$ follow
$u$ in $\iota$.

Fix $u$, $s$ and $t$. At most two $v\in\cU$ give $Q_uQ_v\ne0$. For $t=0$
there is one candidate. For $t\ge1$, the parent of each candidate has a
subtree meeting $\mathcal Z$, by maximality. If two such parents $v_1,v_2$
occur, with $v_1$ nearer to $u$, a vertex of $\mathcal Z$ below $v_1$
follows $u$ in one order and every child of $v_2$ in the other. Then
$Q_uQ_v$ forces both of its entries to vanish, which is impossible. So the
row and column sums of $(\|A_uA_v^*\|)$ are bounded by
$1+2\sum_{s,t\ge0}2^{-(s+t)/2}$, and Schur's test proves \eqref{ordered}.

\subhead{The bilinear estimate}
Without the condition on $\gamma$, we show that
$|\int FG\,\overline{b_0}|\lesssim\|F\|_2\|G\|_2$ for $F,G\in\cH$. Fix
$\ell$. If frequencies of $F$ and $G$ pair with the summand of $\ell$, then
neither has nonzero entries after $\ell$ in either order, since at the last
such entry both would be nonnegative and one positive. Their entries at
$\ell$ are nonnegative with sum $1$ in each order. For $i,j\in\{0,1\}$ let
$Q_\ell^{ij}$ project onto the frequencies in $\cC$ with no entries after
$\ell$ and with entries $i$ and $j$ at $\ell$. So $Q_\ell^{00}=Q_\ell$, and the
summand of $\ell$ splits into the four terms
\[
 \int Q_\ell^{ij}F\cdot Q_\ell^{1-i,1-j}G\cdot\overline{e(x_\ell+y_\ell)}\,\widetilde W_\ell\,dm .
\]
For $(i,j)\ne(0,0)$ the ranges of $Q_\ell^{ij}$ are orthogonal in $\ell$. So
Cauchy--Schwarz bounds the two terms with $i+j=1$, and Cauchy--Schwarz with
weight $\widetilde W_\ell$ together with \eqref{ordered} bounds the other two.

\subhead{Transfer to $\T^2$}
Let
$\Phi(\alpha,\beta)=\big(\sum_vM_{\iota(v)}\alpha_v,\sum_vM_{\kappa(v)}\beta_v\big)$.
Each coordinate is a base-$N$ expansion with digits ordered by $\iota$,
respectively $\kappa$, and $b$ arises from $b_0$ by replacing
$e(\alpha\cdot x+\beta\cdot y)$ with $z^{\Phi_1(\alpha,\beta)}w^{\Phi_2(\alpha,\beta)}$.
For $r\ge1$ let $\mathcal B_r$ be the set of frequencies with entries in
$[-r,r]$, and let $N\ge2r+2D+2$. Then $\Phi$ is injective on the frequencies
of $b_0$, and for $a\in\mathcal B_r$, $a'\in\mathcal B_{r+D}$ with
$\Phi(a+a')\ge0$ we have $a+a'\in\cC$, since the last nonzero digit
determines the sign.

For analytic polynomials $f,g$ on $\T^2$ and $c\in\Z^2$ define $F_c,G_c$ by
\[
 \hat F_c(a)=\ind_{\mathcal B_r}(a)\,\hat f(c+\Phi a),\qquad
 \hat G_c(a')=\ind_{\mathcal B_{r+D}}(a')\,\hat g(\Phi a'-c).
\]
Pairs of their frequencies sum into $\cC$. Let $a_0$ have as components the
least first component in $\le_\iota$ and the least second component in
$\le_\kappa$ among the frequencies of $F_c$. Then the frequencies of $F_c$
lie in $a_0+\cC$ and those of $G_c$ in $-a_0+\cC$. Multiplying $F_c$ and
$G_c$ by opposite characters puts them in $\cH$ without changing their
product or norms. Summing the bilinear estimate over $c$ and substituting
$c+\Phi a$ gives
\begin{align*}
 \#\mathcal B_r\,|\Gamma_b(f,g)|
 &\lesssim\Big(\sum_c\|F_c\|_2^2\Big)^{1/2}\Big(\sum_c\|G_c\|_2^2\Big)^{1/2}\\
 &=(\#\mathcal B_r\,\#\mathcal B_{r+D})^{1/2}\|f\|_2\|g\|_2 .
\end{align*}
Since $\#\mathcal B_{r+D}/\#\mathcal B_r\to1$ as $r\to\infty$, taking $r$
large and then $N\ge2r+2D+2$ proves \eqref{hankelbound}.\hfill$\square$

\end{document}